\documentclass[12pt]{amsart}
\usepackage{hyperref,color}
\usepackage[margin=1.2in]{geometry}
\usepackage{comment}
\usepackage{cite}

\theoremstyle{plain}
\newtheorem{cor}{Corollary}
\newtheorem{theo}[cor]{Theorem}
\newtheorem{lemma}[cor]{Lemma}
\newtheorem{prop}[cor]{Proposition}

\theoremstyle{definition}

\newtheorem{remark}[cor]{Remark}

\numberwithin{cor}{section}
\numberwithin{equation}{section}

\newcommand{\R}{\mathbb R}

\newcommand{\rn}{\rbig^n}

\newcommand{\rbig}{{\mathbb{R}}}
\newcommand{\re}[1]{(\ref{#1})}
\newcommand{\begeqa}{\begin{eqnarray}}
\newcommand{\eneqa}{\end{eqnarray}}
\newcommand{\begeqaet}{\begin{eqnarray*}}
\newcommand{\eneqaet}{\end{eqnarray*}}
\newcommand{\beeq}{\begin{equation}}
\newcommand{\eeq}{\end{equation}}
\newcommand{\beeqs}{\begin{equation*}}
\newcommand{\eeqs}{\end{equation*}}

\newcommand{\lst}{{s_\star}}
\newcommand{\xun}{x_1}
\newcommand{\dom}{\partial \Omega}
\newcommand{\tlam}{T_s}
\newcommand{\tmu}{T_\mu}
\newcommand{\dlam}{D_s}
\newcommand{\wlst}{w_{\lst}}
\newcommand{\tlst}{T_{\lst}}
\newcommand{\slst}{\Sigma_\lst}
\newcommand{\slam}{\Sigma_s}

\newcommand{\wlam}{w_s}
\newcommand{\xlam}{x^s}

\newcommand{\lsc}{\langle}
\newcommand{\rsc}{\rangle}

\newcommand{\refl}{\mathcal R}
\newcommand{\reflp}{\mathcal R'}

\newcommand{\Mp}{\mathcal M^+}
\newcommand{\Mm}{\mathcal M^-}
\newcommand{\tr}{\operatorname{tr}}

\newcommand{\norm}[1]{\left\lVert #1\right\rVert}

\begin{document}
\title[Overdetermined problems for nonsmooth  elliptic operators]{Overdetermined problems for nonsmooth fully nonlinear elliptic equations}

\author[B. Sirakov]
{Boyan Sirakov }

\address{B. Sirakov\hfill\break\indent
Pontificia Universidade Cat\'olica do Rio de Janeiro (PUC-Rio)\hfill\break\indent
Departamento de Matem\'atica\hfill\break\indent
Rua Marques de S\~{a}o Vicente, 225, G\'avea\hfill\break\indent
Rio de Janeiro - RJ, CEP 22451-900,\hfill\break\indent
Brasil
}\email{{\tt bsirakov@puc-rio.br}}

\begin{abstract}
We prove that Serrin's classical rigidity result from 1971 is valid for overdetermined nonlinear elliptic problems involving non-differentiable operators such as Pucci operators. For positive boundary gradient, we introduce an approach based on a hodograph transform and reflection which permits us to dispense with the use of  the so-called corner lemma in the  moving planes method, thus  also giving an alternative proof of Serrin's result. The case of vanishing boundary gradient is treated  through a matrix estimate and  a barrier in a subcone of a quarter-space.

\end{abstract}


\maketitle

\section{Introduction}
We are interested in overdetermined boundary-value problems for uniformly elliptic PDE, governed by  fully nonlinear operators. A particular case of our results  is the following theorem, where we denote by $\mathcal{M}$ a Pucci maximal or minimal operator $\mathcal{M}^\pm_{\lambda,\Lambda}$ for some $0<\lambda<\Lambda$, as in \eqref{defpucci} below.

\begin{theo}\label{theo1} Let $\Omega$ be a bounded domain in $\rn$, $n\ge2$, with $C^{2,\gamma}$-smooth boundary, for some $\gamma>0$. Let $f$ be a locally Lipschitz continuous function on $[0,\infty)$, and $c_0\ge0$. If there exists a viscosity solution of the problem
\beeq\label{princ}
\left\{
\begin{array}{rclcl}
\mathcal{M}(D^2u) +f(u)&=&0&\mbox { in }& \Omega\\
u&>&0&\mbox { in }& \Omega\\
u&=&0&\mbox{ on }& \partial\Omega\\
|D u|&=&c_0&\mbox{ on }& \partial\Omega,
\end{array}
\right.
\eeq
then $\Omega$ is a ball.
\end{theo}

Previous results were stated under the additional assumptions (see \cite{BD} and \cite{SS2}, the main references for our  problem) that either (i) $|\Lambda/\lambda-1|<\epsilon$, for some small $\epsilon>0$ depending on $n,\lambda,\Lambda, \gamma, \Omega$, or (ii) $n=2$ and $f(0)\ge0$, or (iii) $\Omega$ is strictly convex and $f(0)\ge0$. We remove these  assumptions here, through a new method which we expect to have applications which go further than fully nonlinear overdetermined problems.

Serrin's theorem states that if $\mathcal{M}(D^2u)$ is the Laplacian (or $\mathcal{M}$ is replaced by a member of a class of more general quasilinear operators), and a classical solution of \re{princ} exists, then $\Omega$ is a ball.
A very large number of extensions of Serrin's theorem can be found in the literature, and  the last thirty years have seen an explosion of works on overdetermined elliptic problems. A full bibliography is totally out of reach; we refer to \cite{ABBM, BD, BLP, BF, BNST, Br, BK, CIP, Cav, CR, CS, CS2, CDP, CMV, CH, DPW, En, EFRS, EHR, ES, FJ, FK, Fol, FV1, FV2, FG, FGK, GM, GMY, GL, GV, HHP, KS, MS, Mir, NT, PT, Pr, Ra, Re1, RRS, RRS2, RSW, RSW2, Si, Sto, WW, We} and the references in these papers, for related symmetry results for various elliptic operators, in various geometries, and a variety of methods of proof. We next recall the  difficulty in the fully nonlinear case.

As explained in detail for instance in the introduction of \cite{SS2}, see also \cite{BD}, the main obstacle in applying  Alexandrov--Serrin's original method of moving planes to fully nonlinear equations lies in the lack of a crucial ingredient of Serrin's proof, the so-called ``corner lemma" (see Lemmas 1 and 2 in \cite{Se}), which is used when a moving plane reaches a critical position of ``orthogonality". The corner lemma is an essentially linear result, so is not available in general for fully nonlinear equations. To date the known way to circumvent this lack  is to assume that the operator is locally close to a linear one (for instance as in (i) above) in a neighborhood of a corner point, so the comparison function in the moving planes method increases almost quadratically close to that point, which contradicts a fixed $\alpha>0$ in a $C^{2,\alpha}$-Taylor expansion. This close-to-linear assumption on the second-order operator $F(D^2u)$ is verified if it is $C^1$-smooth, at least in a neighborhood of possible Hessians at corner points. The approach developed in \cite{SS2} for cases (ii) and (iii) relies on the nonsingularity of $D^2u$ at points of orthogonality for sufficiently many directions. We require no such nondegeneracy assumption here. 

For a general Pucci operator no treatment of corner points is available and the question whether Theorem \ref{theo1} holds has been open for some time (see the discussion in \cite[p. 991]{SS2}). What we will show here is that we do not actually need a corner lemma when orthogonality is reached. A moving planes contradiction can be obtained  from the Hopf--Oleinik lemma alone when $c_0>0$, whereas for $c_0=0$ it is always possible to contradict a $C^{2,\alpha}$ expansion.

The idea in the case $c_0>0$ is to make a hodograph transformation in a neighborhood of an orthogonality point, and instead of comparing $u$ with its reflection, make a comparison between the ``inverse height" function of $u$ ($h(x^\prime,t)$ defined by $u(x^\prime,h(x^\prime,t))=t$) and its reflection. It turns out that the difference of the inverse heights satisfies the same type of elliptic inequalities as the difference of $u$, but in a quarter-space. Crucially, the overdetermined condition leads to a specific oblique boundary condition for the difference between inverse heights which in turn permits us to reflect the supersolution inequality for this difference with respect to the plane $t=0$ and obtain the inequality in a half-space. Then the Hopf lemma at the origin provides a contradiction if orthogonality occurs without symmetry.

Thus we develop a method that dispenses with Serrin's corner lemma in a class of nondegenerate scalar overdetermined elliptic problems with $c_0>0$ which applies even when the difference is controlled only by Pucci inequalities.
We expect this observation to have wider use. For instance, in a forthcoming work, we develop this approach to obtain quantitative symmetry estimates for overdetermined problems governed by general rotationally invariant uniformly elliptic operators, including Pucci operators.

We note that the hodograph transformation is a well-known tool, and has been used in the elliptic theory at least since the classical paper \cite{KN}. For symmetry in overdetermined problems it was used in \cite{CEW, Hur, Mat}, where  two-dimensional water-wave problems involving the Laplace operator with a non-constant boundary overdetermination were studied, and most notably, the symmetry result still relied on the linear Serrin corner lemma.

The case $c_0=0$ is treated separately. In this case the symmetry can be proven with an argument similar in spirit to the already known ones (contradiction with a $C^{2,\alpha}$-expansion), although there are some subtleties. Since the Hessian of $u$ at the boundary has rank one, we can show that the difference of the nonlinear operator~$F$ evaluated at  points close to an orthogonality point (with interior normal $e_n$) and their reflection can be bounded below, pointwise, by  linear operators whose second-order matrix has coefficients $a_{in}$, $i<n$, which are small. For such operators one can construct barriers in a truncated cone close to the point, whose homogeneity is arbitrarily close to two. However the derivatives of $u$ satisfy two-sided Pucci bounds and vanish on the boundary,  thus are $C^{1,\alpha}$ at the boundary for some fixed $\alpha>0$, which leads to a contradiction.

Next we state a more general result. We assume that $F(D^2u, |D u|)$ is a rotationally invariant fully nonlinear uniformly elliptic operator, that is,
\begin{itemize}
\item[(H1)] $F(Q^TMQ,p)=F(M,p)$ for each orthogonal matrix $Q$ and  $M\in \mathcal S_n$, $p\in \R_+$,
\end{itemize}
\begin{itemize}
 \item[(H2)]  $F(0,0)=0$ and there exist numbers $\Lambda\ge\lambda>0$, $k\ge0$,  such that for any $A,B\in \mathcal S_n$, $p,q\in \R_+$,
     \beeq\label{elip}
 \mathcal{M}_{\lambda, \Lambda}^+(A-B) +k|p-q| \ge  F(A,p)-F(B,q)\ge \mathcal{M}_{\lambda, \Lambda}^-(A-B)-k|p-q|.
     \eeq
 \end{itemize}
We denote by $\mathcal{M}_{\lambda, \Lambda}^\pm(M)$  the extremal Pucci operators, and recall that, if $M$ is a symmetric matrix with eigenvalues $\mu_1,\ldots,\mu_n$, then $\mathcal{M}_{\lambda, \Lambda}^+(M) =-\mathcal{M}_{\lambda, \Lambda}^-(-M)$ and
\beeq\label{defpucci}
\mathcal{M}_{\lambda, \Lambda}^-(M) = \lambda\sum_{\mu_k>0} \mu_k +\Lambda\sum_{\mu_k<0} \mu_k = \inf_{\lambda I \le A\le \Lambda I}\mathrm{tr}(AM).
\eeq

\begin{theo}\label{theo2} Assume (H1)-(H2). Let $\Omega$ be a bounded domain in $\rn$, $n\ge2$, with $C^2$-smooth boundary. Let $f$ be a locally Lipschitz continuous function on $[0,\infty)$, and $c_0\ge0$. If there exists a  solution $u\in C^2(\overline{\Omega})$ of the problem
\beeq\label{princgen}
\left\{
\begin{array}{rclcl}
F(D^2u,|Du|) +f(u)&=&0&\mbox { in }& \Omega\\
u&>&0&\mbox { in }& \Omega\\
u&=&0&\mbox{ on }& \partial\Omega\\
|D u|&=&c_0&\mbox{ on }& \partial\Omega,
\end{array}
\right.
\eeq
then $\Omega$ is a ball.
\end{theo}

\begin{remark} {\it Theorem \ref{theo1} follows from Theorem \ref{theo2} by the global Evans–Krylov regularity theory for convex or concave uniformly elliptic equations: any viscosity solution of \eqref{princ} belongs to \(C^{2,\alpha}(\overline\Omega)\) for some \(\alpha>0\) (see for instance \cite[Theorem 1.4]{SS}). We further note that there is no assumption such as H\"older or Dini continuity of $D^2u$ or of the Hessians of the local graphs representing~$\partial\Omega$ in Theorem \ref{theo2}.

For the proof of Theorem \ref{theo2} it is actually sufficient to assume that $u$ is a viscosity solution in $\Omega$ and $u$ is $C^2$ in a neighborhood of $\partial\Omega$ in $\overline{\Omega}$.
Furthermore, if $F$ is convex or concave in its matrix argument, in the case $c_0>0$ it is sufficient to assume that $u$ is a viscosity solution  and $\partial\Omega$ is $C^{1,\gamma}$-smooth, since then it is known that $u$ is $C^1$ up to the boundary (see for instance \cite[Corollary 7.5]{LWZ}) and then, after rescaling and extending $u$ by zero outside $\Omega$,  by the recent   \cite[Theorem 1.5]{CV} $\partial\Omega$ has to be in $C^{2,\alpha}$ and the solution is in  $C^{2,\alpha}$ in a neighborhood of the boundary.
}
\end{remark}

The paper is organized as follows. In the next preliminary section we very briefly review the moving planes method and introduce some notations. Section \ref{seccpos} contains the proof of Theorem \ref{theo2} in the case $c_0>0$ and the treatment of the corner situation by reflection  and Hopf lemma. In Section \ref{seccnul} we give the proof for $c_0=0$ and in the appendix we collect some computations postponed for the sake of fluidity of exposition.

\section{The moving planes method and its corner situation}
\label{sect-movingplanes}

We quickly review the  moving planes method of Alexandrov and Serrin (see \cite{Se,BN}), which nowadays is a very standard tool in the theory of elliptic PDE. We want to  show that for every direction $e\in \rn$, $|e|=1$, there exists $s=s(e)\in\rbig$ such that the domain
and the solution are symmetric with respect to the hyperplane
$\tlam=\{x\in\rn\,|\,  x\cdot e=s\}$, and that $u$ is strictly decreasing along lines parallel to \(e\) on the side \(x\cdot e>s(e)\).

Fix for instance $e=e_1=(1,0,\ldots,0)$ and  set
for any $s\in\rbig$
$$
\begin{array}{rcl}
\tlam&=&\{x\:|\: \xun=s\}\,,\qquad \dlam =\{x\:|\:
\xun>s\}\,,\qquad \slam=\dlam\cap\Omega,\\
\xlam&=&(2s-\xun,x_2,\ldots,x_n)\;-\;\mbox{the reflection  of
}x \mbox{ with
    respect to }\tlam,\\
v_s(x) &=&u(\xlam),\qquad  \wlam(x)=v_s(x)-u(x)\,, \qquad
\mbox{ provided }\,x \in\slam,\;x^s\in\Omega,\\ d_0&=&
\inf\{s\in\rbig\;\:|\:\; \tmu\cap\overline{\Omega}=\emptyset\;
\mbox{ for all }\:\mu>s\}.
\end{array}
$$

It  follows from hypothesis (H1) that the function $v_s$ satisfies the same equation as $u$ in $\slam$ for $d_0>s\ge\lst$ defined below, so by (H2) and the Lipschitz continuity of $f$ we get that $\wlam$ is a solution of
\beeq\label{baseineq}
\mathcal{M}_{\lambda, \Lambda}^-(D^2\wlam) - k|D \wlam| -l|\wlam|\le 0\qquad \mbox{in }\; \slam;
\eeq
here $l\ge0$ denotes the Lipschitz constant of $f$ on the interval $[0,\max_\Omega u]$. If $u$ is only a viscosity solution of \re{princgen}, see for instance Proposition 2.1 in \cite{dLS} for the derivation of \re{baseineq}. In  \cite{dLS} it is proved that if $\Omega$ is a ball, then any solution of \re{princ} is radial; this result does not require the Neumann hypothesis in \re{princ}.

Exactly as in the proof of Theorem~1.1 in \cite{Li} or Theorem 1.1 in \cite{dLS} (where more details on the moving planes method can be found) we can show that a hyperplane starting from  $s= d_0$ and moving to the left will move  as long as the reflection  of
$\slam$ with respect to $\tlam$ is contained in $\Omega$, and at least down to
 position $s=\lst$ (the critical position),
where
$$
\lst=\inf\{s\leq d_0\;\:|\:\;{({\Sigma_\mu})}^\mu\subset\Omega\;
\mbox{ and }
\lsc \nu(x),e\rsc\;<0
\mbox{ for all } \mu>s,\;x\in T_{\mu}\cap \dom\}
$$
(an upper index means reflection  with respect to the
hyperplane with the same index). We denote by $\nu(x)$ the interior normal to $\partial \Omega$ at $x$. In addition, we   have
$\wlam>0$ in $\slam$ for all $d_0>s>\lst$, and hence $\wlst\ge 0$ in $\slst$.

At least one of the following two events occurs:
\begin{itemize}
\item[(i)]\ the reflection  of $\dom\cap\partial\slst$ with respect to $\tlst$ is internally
tangent to $\dom$ at a point away from the moving plane;
\item[(ii)]\ $\tlst$ is orthogonal to $\dom$ at some point $Q\in \partial\Omega\cap \tlst$.
\end{itemize}

If (i) occurs we have $\wlst\ge0$ in $\slst$, $\wlst(P^\lst)=\frac{\partial \wlst}{\partial \nu}(P^\lst)=0$, if $P$ is the point of tangency. The classical Hopf-Oleinik lemma (see for instance \cite[Proposition 4.5, Remark 4.6]{SS2} for viscosity solutions) applied to \re{baseineq} implies $\wlst\equiv0$ in the connected component of $\slst$, which means $\Omega$ is symmetric in the direction $e$, and we are done, as explained in the following paragraph.

On the other hand, the event (ii) is more difficult to treat.
To prove Theorems \ref{theo1}-\ref{theo2} we need an argument that implies $w_{\lst} \equiv 0$ in a neighborhood of $Q$ in $\slst$.  Then by the strong maximum principle $w_{\lst} \equiv 0$ in the connected component $\mathcal C$ of $\slst$ containing this neighborhood. Thus, since $u>0$ in $\Omega$,  the reflection of  $\partial \mathcal C\setminus T_\lst$  also belongs to $\partial \Omega$. Hence $\mathcal C$, its reflection, and the portion of the moving plane between them form a relatively open and closed subset of \(\Omega\), and connectedness gives global symmetry of $\Omega$. Since $u>0$ is strictly decreasing away from each  plane of symmetry and $u=0$ on $\partial \Omega$, annuli are excluded, so the domain $\Omega$ is a ball.

After translation and rotation, we can assume $Q=0$ and $\lst=0$, $T=T_0=\{x_1=0\}$ and the inward normal to $\partial\Omega$ at $0$ is $e_n$. Orthogonal contact means precisely that the direction $e_1$ lies in the tangent plane to $\partial\Omega$ at $0$. Write $x=(x',x_n)$ with $x'\in\R^{n-1}$, and let
\[
\refl(x_1,x_2,\ldots,x_n)=(-x_1,x_2,\ldots,x_n),\qquad \reflp x'=(-x_1,x_2,\ldots,x_{n-1}),
\]
and let $R,R'$ be the reflection  matrices in $\R^n$ and $\R^{n-1}$ respectively, that is, the diagonal matrices whose first entry is $-1$ and all other entries on the diagonal are $1$; we have $Rx=\refl(x_1,x_2,\ldots,x_n)$, $R'x'=\reflp(x_1,x_2,\ldots,x_{n-1})$.

By the assumption on $\partial\Omega$, there is a ball $\mathcal{O}$ centered at $0\in \R^{n}$ and a neighborhood of $0\in \R^{n-1}$ in which is defined a $C^2$ function $g$ such that
\begin{equation}\label{eq:graph}
\Omega\cap\mathcal{O}=\{x\in\mathcal{O}:x_n>g(x')\},\qquad g(0)=0,\quad Dg(0)=0, \quad |g(x')|\le C_0|x'|^2.
\end{equation}

We end this preliminary section with an observation on the value $c_0$ of the Neumann data  in \re{princgen}. Whenever $c_0>0$ we can assume that $c_0=1$, because for each $r>0$ the function $u_r = u/r$ is a solution of $F_r(D^2 u_r, |Du_r|) + f_r(u_r) =0$, where $f_r(s) = f(rs)/r$, and the operator $F_r(M,p) = F(rM, rp)/r$ satisfies (H1) and (H2) with the same constants in (H2) as $F$, and $f_r$ has the same Lipschitz constant on the range of $u_r$ as $f$ has on the range of $u$.  It is obvious that the moving planes always reach the same positions for $u_r$ as for $u$.
In addition, if $f(0)\ge 0$ then  \eqref{princgen} per se forces $c_0>0$, since $c_0=0$ is excluded by the Hopf lemma, (H2), and the fact that $u$ is a positive solution of $F(D^2u, |Du|) + c(x) u=-f(0)\le 0$ where $c(x)$ is a bounded function (take $c = (f(u)-f(0))/u$ if $u\not=0$ and $c=0$ otherwise).

\section{Proof of Theorem \ref{theo2} in the case $c_0>0$}\label{seccpos}

As we just noted, we can assume $c_0=1$.
Since $Du(0)=e_n$, by continuity of the gradient and further shrinking $\mathcal{O}$ in \eqref{eq:graph}
\begin{equation}\label{eq:unbounds}
1/2\le u_{x_n}\le 2\qquad\mbox{in }\;\Omega\cap\mathcal{O}.
\end{equation}
 Select $r_0,\delta>0$ such that the set
\[
\mathcal U=\{(x',x_n):|x'|<r_0, 0< x_n-g(x')<\delta\}\subset \Omega\cap\mathcal{O}.
\]
For each fixed $x'$, the function $x_n\mapsto u(x',x_n)$ increases strictly in $[g(x'),g(x')+\delta]$ from~$0$ up to  a value at least $\delta/2$ (since $u_{x_n}\ge 1/2$). Hence for $0\le t<\delta/2$ there is a unique height $h(x',t)$ such that
\begin{equation}\label{eq:inverse}
u(x',h(x',t))=t.
\end{equation}
Assume in addition that $r_0,\delta>0$ are  chosen such that the oscillation of $g$ on $|x'|<r_0$ is smaller than $\delta/4$, and then choose $\rho<\delta/8$ so  that $h(x',t)-g(x')<\delta/4$ provided $t\in[0,\rho]$.

From now on $h(x',t)$ is considered on the cylinder $\hat{\mathcal U}=\{(x',t):|x'|<r_0, 0\le t\le\rho\}$. The base ball of this cylinder is symmetric under $\reflp$, so $h(\reflp x^\prime,t)$ is defined on the same cylinder. By the choice of $\rho$ we also know the reflection  of any physical point $(x',h(x',t))$, $(x',t)\in \hat{\mathcal U}$ with $x_1\ge0$, belongs to $\Omega\cap\mathcal{O}$ when $t>0$ and to $\overline{\Omega}\cap\mathcal{O}$ when $t=0$ (note that $g(\reflp x')\le g(x')$ for $x_1\ge0$, since the reflection of $\overline{\Sigma_0}\cap\partial\Omega$ is in $\overline{\Omega}$).

Further, $h\in C^{2}$ up to $t=0$, since $u$ has that regularity in $\overline{\Omega}\cap\mathcal{O}$. To see this, one can for instance extend $u$ locally as a $C^{2}$ function across $\partial\Omega$, apply the ordinary inverse function theorem, and then retain only $t\ge0$ (of course no equation is imposed on the auxiliary extension of $u$).

Define
\begin{equation}\label{eq:Hdef}
h^R(x',t)=h(\reflp x',t),\qquad
H(x',t)=h(x',t)-h^R(x',t).
\end{equation}

Since $u(\refl x)\ge u(x)$ and $u$ is increasing in its last variable, we have $H(x',t)\ge 0$ for $(x',t)\in \hat{\mathcal U}$ with $x_1\ge0$ (note the inversion in sign, $H=h-h^R$ has the same nonnegative sign as $w=u\circ\refl-u$).

The  identities \eqref{eq:Hdef} also give
\begin{equation}\label{eq:Hplane}
H(\reflp x',t)=-H(x',t),\qquad H=0\text{ on }\{x_1=0\},
\end{equation}
while on $t=0$,
\[
h(x',0)=g(x'), \qquad H(x',0)=g(x')-g(\reflp x').
\]
Consequently,
\begin{equation}\label{eq:Hderivativezero}
H_{x_1}(0,0)=g_{x_1}(0)+g_{x_1}(0)=0.
\end{equation}
Our goal is to show that $H=0$ in $\hat{\mathcal U}$ for some (possibly smaller) $r_0>0$, $\rho>0$. If this fails, the contradiction we will obtain is with the \emph{first derivative} identity \eqref{eq:Hderivativezero}.

The information we need on $H$ is contained in the following proposition.

\begin{prop}\label{eqforH}
For some $r_0>0$, $\rho>0$ the  function $H$ satisfies
\begin{equation}\label{eq:mixedsystem}
\begin{cases}
\Mm_{\lambda_*,\Lambda_*}(D^2H)-K|DH|\le0,&(x',t)\in \hat{\mathcal U},\\
H\ge0,&x_1>0, t\ge0,\\
H=0,&x_1=0, t\ge0,\\
H_t-\beta(x')\cdot D'H=0,&t=0, x_1>0,
\end{cases}
\end{equation}
for a vector field $\beta\in C^1(\{|x'|<r_0\})$ such that $\beta(0)=0$ and $\beta(\reflp x')=\reflp\beta(x')$, in particular,
\begin{equation}\label{eq:betatangent}
\beta_1=0\text{ on }\{x_1=0\},\qquad
|\beta_1(x')|\le \|D\beta\|_{L^\infty(B_{r_0})}  |x_1|.
\end{equation}
The constants $r_0,\rho>0$, $0<\lambda_*<\Lambda_*$, $K>0$, as well as the $C^1$-norm of $\beta$ depend only on $n,\lambda,\Lambda, k,$ $\|u\|_{C^2(\overline{\Omega}\cap\mathcal{O})}$, and the $C^2$-norm of $\partial\Omega\cap \mathcal{O}$.
\end{prop}

\begin{proof}

We start by computing the derivatives of the hodograph transformation. All derivatives of $h$ here are taken with respect to $y=(x',t)$. Write $P=(p,q)$ for $p\in\R^{n-1}$, $q>0$, and define the $n\times n$ matrices
\begin{equation}\label{eq:JB}
J=J(P)=\begin{pmatrix}I_{n-1}&0\\p^T&q\end{pmatrix},\qquad
J^{-1}=B=B(P)=\begin{pmatrix}I_{n-1}&0\\-p^T/q&1/q\end{pmatrix}.
\end{equation}
If we set
\begin{equation}\label{eq:pq}
p=D'h\in\R^{n-1},\qquad q=h_t>0,
\end{equation}
and define the inverse coordinate map
\[
X(y)=X((x',t))=(x',h(x',t)),
\]
then
$DX = J(P)$, $DX^{-1}=B(P)$.

Differentiating $u\circ X=t$ in $x_i$, $i<n$, and in $t$,  gives
\[
u_{x_i}\circ X+(u_{x_n}\circ X)h_{x_i}=0,\qquad
(u_{x_n}\circ X)h_t=1.
\]
Thus for $p,q$ defined in \eqref{eq:pq}
\begin{equation}\label{eq:gradient}
q=\frac1{u_{x_n}\circ X},\qquad
p_i=-\frac{u_{x_i}\circ X}{u_{x_n}\circ X}=-q\,u_{x_i}\circ X,
\qquad Du\circ X=\frac{(-p,1)}q.
\end{equation}
The bounds \eqref{eq:unbounds} on $u_{x_n}$ imply $1/2\le q\le 2$. Boundedness of $Du$ then bounds $p$, and consequently bounds $J(P)$, $B(P)$, and their inverse norms.

For indices $a,b\in\{1,\ldots,n\}$ in the $y$ coordinates, the second chain rule reads
\[
\partial_{ab}(u\circ X)
=\sum_{i,j=1}^n (u_{x_ix_j}\circ X)X_{i,a}X_{j,b}
 +\sum_{i=1}^n (u_{x_i}\circ X)X_{i,ab}.
\]
The left-hand side is zero because $u\circ X=t$ is affine. Only the last component of $X$ has nonzero second derivatives, and $u_{x_n}\circ X=1/q$. In matrix form,
\begin{equation}\label{eq:hessianidentity}
J^T(D^2u\circ X)J+q^{-1}D^2h=0,
\end{equation}
hence
\begin{equation}\label{eq:hessiantransform}
D^2u\circ X=-q^{-1}B^TD^2hB, \qquad\mbox{or}\qquad
D^2h=-qJ^T(D^2u\circ X)J.
\end{equation}
Thus a bounded $D^2u$ gives a bounded hodograph Hessian $D^2h$.

For any $P=(p,q)$ with $q>0$, define
\begin{equation}\label{eq:transformed-arguments}
\mathcal T_P(N)=q^{-1}B(P)^TNB(P),
\qquad
\mathcal S(P)=q^{-1}\sqrt{1+|p|^2}.
\end{equation}
The formulas \eqref{eq:gradient}, \eqref{eq:hessiantransform} above say precisely that
\[
D^2u\circ X=-\mathcal T_{Dh}(D^2h),
\qquad |Du|\circ X=\mathcal S(Dh).
\]
Substitution into the differential equation in \eqref{princgen} gives
\begin{equation}\label{eq:Gh}
G(D^2h,Dh,t)=0,
\end{equation}
where
\begin{equation}\label{eq:Gdef}
G(N,P,t)=-F\bigl(-\mathcal T_P(N),\mathcal S(P)\bigr)-f(t).
\end{equation}
The sign makes $G$ increasing in $N$. Note the equation is independent of the value of $h$, and we use neither positive homogeneity nor the Pucci  duality $\mathcal{M}^+(N)=-\mathcal{M}^-(-N)$.

Using \eqref{eq:gradient}   fix $t_0>0$ such that the compact convex set
$\mathcal P=\{|p|\le t_0,\;1/2\le q\le 2\}$
contains the gradients of both $h$ and $h^R$ in $\hat{\mathcal U}$. Set
\[
B_0=\sup_{\mathcal P}\norm{B(P)},\qquad
J_0=\sup_{\mathcal P}\norm{B(P)^{-1}}=\sup_{\mathcal P}\norm{J(P)}.
\]
For $E\ge0$, the matrix $\mathcal T_P(E)$ is nonnegative. Applying ellipticity to the difference
\[
G(N+E,P,t)-G(N,P,t)
=F(-\mathcal T_P(N),\mathcal S(P))
-F(-\mathcal T_P(N)-\mathcal T_P(E),\mathcal S(P))
\]
gives by \eqref{eq:transformed-arguments}
\begin{equation}\label{eq:Gelliptic}
{\lambda}q^{-1}\tr(B^TEB)
\le G(N+E,P,t)-G(N,P,t)
\le \Lambda q^{-1} \tr(B^TEB).
\end{equation}
If $\mu_i\ge0$ are the eigenvalues of $E$ and we diagonalize $E=\sum_{j=1}^n\mu_jv_jv_j^T$ for some $v_j\in \mathbb{R}^n$ with $|v_j|=1$, we get
\[
\tr(B^TEB) = \sum \mu_j|B^Tv_j|^2,
\]
hence we can take
\begin{equation}\label{eq:lambdastar}
\lambda_*=\lambda/(2J_0^2),
\qquad \Lambda_*=2\Lambda B_0^2,
\end{equation}
to get for arbitrary symmetric matrices $M,N$,
\begin{equation}\label{eq:Gextremal}
\Mm_{\lambda_*,\Lambda_*}(M-N)
\le G(M,P,t)-G(N,P,t)
\le\Mp_{\lambda_*,\Lambda_*}(M-N).
\end{equation}

Furthermore, since the matrices $B(P)$ depend smoothly on $P=(p,q)$ for $q>0$, we can choose $C_B$ such that
\[
\norm{B(P)-B(Q)}\le C_B|P-Q|\qquad\mbox{for }P,Q\in\mathcal P.
\]
Writing $Q=(\widetilde p,\widetilde q)$, for $P,Q\in \mathcal P$ we have
\[
\mathcal T_P(N)-\mathcal T_Q(N)
=(q^{-1}-\widetilde q^{-1})B(P)^TNB(P)+\widetilde q^{-1}\bigl(B(P)^TNB(P)-B(Q)^TNB(Q)\bigr).
\]
Also
\[
B(P)^TNB(P)-B(Q)^TNB(Q)
=[B(P)-B(Q)]^TNB(P)+B(Q)^TN[B(P)-B(Q)].
\]
Consequently (we recall $1/2\le q,\widetilde q\le 2$),
\begin{equation}\label{eq:T-lipschitz}
\norm{\mathcal T_P(N)-\mathcal T_Q(N)}
\le C_T\norm N\,|P-Q|,
\qquad
C_T=4B_0^2+4B_0C_B.
\end{equation}

The function $p\mapsto\sqrt{1+|p|^2}$ is globally Lipschitz with constant one. Thus
\[
|\mathcal S(P)-\mathcal S(Q)|
\le 2|p-\widetilde p|
+4\sqrt{1+t_0^2}|q-\widetilde q|
\le C_S|P-Q|,
\qquad C_S=2+4\sqrt{1+t_0^2}.
\]
From \eqref{elip}, using the operator norm for matrices,
\[
|F(S,r)-F(T,s)|\le n\Lambda\norm{S-T}+k|r-s|.
\]
Therefore, when $\norm N\le L_h$,
\begin{equation}\label{eq:Glipschitz}
|G(N,P,t)-G(N,Q,t)|\le K|P-Q|,
\qquad K=n\Lambda C_TL_h+kC_S,
\end{equation}
where $L_h$ is a uniform bound for the Hessians of the two inverse heights, which follows from the $C^2$  regularity of $u$ and \eqref{eq:hessiantransform}. We note \eqref{eq:Glipschitz} is a Lipschitz estimate on a bounded  set of matrices $N$ determined by $u$, not a bound independent of $\norm N$.

Thus \eqref{eq:Gh} is a standard uniformly elliptic equation for the inverse function $h$. Let us check the reflection  $h^R$ satisfies the same equation.  If  $R=\operatorname{diag}(-1,1,\ldots,1)$ is the reflection in $x_1$ which acts on $y=(x',t)$, the inverse of the Jacobian satisfies by \eqref{eq:JB}
\[
B(RP)=RB(P)R.
\]
The last component $q$ of $P=(p,q)$ is unchanged by $R$, and $|R'p|=|p|$. Hence
\[
\mathcal T_{RP}(RNR)=R\mathcal T_P(N)R,
\qquad \mathcal S(RP)=\mathcal S(P).
\]
The orthogonal invariance of $F$ then gives
\begin{equation}\label{eq:Gcovariance}
G(RNR,RP,t)=G(N,P,t),
\end{equation}
so it follows from the chain rule that $h^R(y)=h(Ry)$ solves exactly the same equation as $h$.

Therefore we can take the difference of these two equations and standardly infer (note the two terms $-f(t)$ are identical and cancel)
\begin{equation}\label{eq:Hineq}
\Mm_{\lambda_*,\Lambda_*}(D^2H)-K|DH|\le0
\le\Mp_{\lambda_*,\Lambda_*}(D^2H)+K|DH|.
\end{equation}

It remains to verify the oblique boundary condition in \eqref{eq:mixedsystem}. As we already noted
\[
|Du|\circ X=\frac{\sqrt{1+|D'h|^2}}{h_t},
\]
so on  $t=0$, the constant gradient condition $|Du|=1$ gives
\begin{equation}\label{eq:bernoulliheight}
h_t(x',0)=\sqrt{1+|D'h(x',0)|^2}.
\end{equation}
Subtracting the identical formula for $h^R$, since
 $h(\cdot,0)=g$, we obtain
\begin{equation}\label{eq:oblique}
H_t-\beta(x')\cdot D'H=0\quad\text{on }t=0,
\end{equation}
with
\begin{equation}\label{eq:betadef}
\beta(x')=
\frac{Dg(x')+Dg^R(x')}
{\left(\sqrt{1+|Dg(x')|^2}+\sqrt{1+|Dg^R(x')|^2}\right)},
\qquad g^R=g\circ\reflp.
\end{equation}
Thus $g\in C^2$ implies $\beta\in C^1$. The gradient of the reflected boundary graph $g^R$ is $Dg^R(x')=\reflp Dg(\reflp x')$ so
 \eqref{eq:betadef} implies $\beta(0)=0$ (recall $Dg(0)=0$) and
\begin{equation}\label{eq:betapar}
\beta(\reflp x')=\reflp\beta(x')
\end{equation}
(the first component of $\beta$ is odd in $x_1$ and the remaining components are even), hence
\begin{equation}\label{eq:betatangent1}
\beta_1=0\text{ on }x_1=0,\qquad \beta(0)=0.
\end{equation}
 Also, obviously,
\begin{equation}\label{eq:beta1bound}
|\beta_1(x')|= |\beta_1(x_1,x^{\prime\prime})-\beta_1(0,x^{\prime\prime})|\le\norm{D\beta}_{\infty}|x_1|
\end{equation}
(this linear bound will ensure that the coordinate change below preserves the positive side of the moving plane). Proposition \ref{eqforH} is proved.
\end{proof}

Proposition \ref{eqforH} says that the vector field $(-\beta(x'),1)$ is orthogonal to $DH(x',t)$ along $\{t=0\}$ and tangent to the moving  plane $\{x_1=0\}$ along that plane. The idea of what follows is that then the change of variables $\Phi:(z',t)\to (z'-t\beta(z'),t)=(x',t)$ is such that (if $\beta$ were sufficiently smooth) $V=H\circ \Phi$ satisfies the same type of extremal inequality as $H$ and $V_t=0$ on $\{t=0\}$, so we can reflect $V$  with respect to $t=0$.

\begin{prop}\label{mapT}

There is a $C^2$ map $T(z',s)$ defined on a sufficiently small neighborhood of the origin $B_\delta\subset\R^n$ with values in a neighborhood of the origin in $\R^{n-1}$ such that
\begin{equation}\label{eq:Ttraces}
\begin{gathered}
T(z',0)=0,\quad |T_1(z',s)|\le (1/2)|z_1|,\\ D'T(z',0)=0,\quad T_s(z',0)=\beta(z'),
\end{gathered}
\end{equation} and
\begin{equation}\label{eq:bdT}
\|T\|_{C^2(B_\delta)}\le C\|\beta\|_{C^1(B_{r_0})},
\end{equation}
for some constants $\delta, r_0,C>0$ depending  on $n,\lambda,\Lambda, k,$ $\|u\|_{C^2(\overline{\Omega}\cap\mathcal{O})}$, and the $C^2$-norm of $\partial\Omega\cap \mathcal{O}$.

If $\beta\in C^2$ as happens if $\partial\Omega$ is $C^3$ and we allow dependence on that norm, the properties in \eqref{eq:Ttraces} can be obtained simply by taking
\begin{equation}\label{eq:Ttracess}
T(z',s)=s\beta(z'), \quad\mbox{ for }\; |z'|<r_0, \;|s|<\left(2\|D\beta\|_{L^\infty(B_{r_0})}\right)^{-1}\,.
\end{equation}
\end{prop}

That \eqref{eq:Ttracess} implies  \eqref{eq:Ttraces} follows immediately from Proposition \ref{eqforH}, in particular from \eqref{eq:betatangent}. If $\beta$ is only $C^1$ we construct $T$ by regularization of $\beta$ with a smooth kernel. Specifically, we use a device from \cite{Lie}: we mollify $\beta$ at distance $\sigma=|s|$ setting  $\beta_\sigma(z')=\int\eta(\xi)\beta(z'-\sigma\xi)\,d\xi$. This smoothing at distance $\sigma=|s|$ supplies second derivatives of $\beta_\sigma$ of size at most $C\omega(\sigma)/\sigma$, where $\omega$ is a modulus of continuity of $D\beta$. Multiplication by $s$ converts this into a vanishing bound $C\omega(|s|)$, keeping the prescribed first normal derivative $T_s(z',0)=\beta(z')$. Only continuity of $D\beta$ is needed for the argument; the detailed computation is given in the appendix.

We now finish the proof of Theorem \ref{theo2} in the case $c_0>0$. Set
\begin{equation}\label{eq:Phi}
\Phi(z',s)=(z'-T(z',s),s).
\end{equation}
The map $\Phi$ is $C^2$ and
\begin{equation}\label{eq:Phitraces}
\Phi(z',0)=(z',0),\qquad
\Phi_s(z',0)=(-\beta(z'),1).
\end{equation}
Because $\beta(0)=0$, we have $D\Phi(0)=I$. The inverse function theorem shows that $\Phi$ is a $C^2$ diffeomorphism on a sufficiently small neighborhood of the origin. In addition, the first and second derivatives of $\Phi$, and the first derivative of its inverse, are bounded in that neighborhood.

Furthermore, $\Phi$ sends $\{z_1=0\}$ and $\{z_1>0\}$ into themselves, by the bound on $T_1$ in \eqref{eq:Ttraces}.
Also, $\Phi_n=s$ exactly. Thus both planes $\{z_1=0\}$, $\{s=0\}$, and their positive sides are preserved by $\Phi$, in a neighborhood of the origin.

Set
\begin{equation}\label{eq:Vdef}
V(z',s)=H(\Phi(z',s)),\qquad s\ge0.
\end{equation}
The chain rule, \eqref{eq:oblique}, and \eqref{eq:Phitraces} give
\begin{equation}\label{eq:Vneumann}
V_s(z',0)=-\beta\cdot D'H+H_t=0.
\end{equation}
Also $V\ge0$ for $z_1>0$ and $V=0$ on $z_1=0$. Let us now record how the differential inequality satisfied by $H$ changes under this change of variables.
Set $J_\Phi=D\Phi$. At $y=(x',t)=\Phi(z)=\Phi(z',s)$,
\begin{equation}\label{eq:D2V}
DV=J_\Phi^T DH,\qquad
D^2V=J_\Phi^TD^2H J_\Phi+\sum_{k=1}^n H_kD^2\Phi_k.
\end{equation}
At each point $y$ we choose a matrix $A(y)$ attaining the minimum $\Mm_{\lambda_*,\Lambda_*}(D^2H(y))$, and set
\[
b(y)=-K\frac{DH(y)}{|DH(y)|}\quad\text{if }DH(y)\ne0,\qquad b=0\quad\text{otherwise}.
\]
Then $\lambda_*I\le A\le\Lambda_*I$, $|b|\le K$, and \eqref{eq:Hineq} gives
\begin{equation}\label{eq:Aha}
\tr(AD^2H)+b\cdot DH\le0.
\end{equation}
Solving \eqref{eq:D2V} for the derivatives of $H$, and defining
\begin{equation}\label{eq:Ahat}
\widehat A=J_\Phi^{-1}AJ_\Phi^{-T},\qquad
\eta_k=\tr(\widehat A D^2\Phi_k),\qquad
\widehat b=J_\Phi^{-1}(b-\eta),
\end{equation}
substitution into \eqref{eq:Aha} gives exactly
\begin{equation}\label{eq:Vlinear}
\tr(\widehat A D^2V)+\widehat b\cdot DV\le0.
\end{equation}
Since $D\Phi$, $(D\Phi)^{-1}$, and $D^2\Phi$ are bounded, there are constants $0<\widehat\lambda\le\widehat\Lambda<\infty$, $\widehat K>0$ such that
\[
\widehat\lambda I\le\widehat A\le\widehat\Lambda I,\qquad
|\widehat b|\le\widehat K.
\]
 For instance, if $L_1=\sup\norm{D\Phi}$ and $L_2=\sup\norm{(D\Phi)^{-1}}$, take
$\widehat\lambda=\lambda_*/L_1^2$, $\widehat\Lambda=\Lambda_*L_2^2$.
The term $\eta$ is bounded by a dimensional constant times $\widehat\Lambda\norm{D^2\Phi}_\infty$, which gives $\widehat K>0$.

Using the extremal representation of $\Mm$ once more, \eqref{eq:Vlinear} implies
\begin{equation}\label{eq:Vineq}
\Mm_{\widehat\lambda,\widehat\Lambda}(D^2V)-\widehat K|DV|\le0.
\end{equation}

Finally, let us check that even extension of $V$ with respect to $s=0$ produces a $C^2$-function. For $z_1>0$ define
\begin{equation}\label{eq:Weven}
W(z',s)=V(z',|s|).
\end{equation}
For  $s<0$,
\[
D'W=D'V(z',-s),\qquad W_s=-V_s(z',-s).
\]
The identity $V_s(z',0)=0$ makes the first derivatives of $W$ match at $s=0$. The pure tangential second derivatives and $W_{ss}$ match automatically. The mixed ones change sign:
\[
W_{z_js}(z',s)=-V_{z_js}(z',-s)\quad(s<0),
\]
but since $V\in C^2$ and $V_s(\cdot,0)=0$, tangential differentiation gives $V_{z_js}(z',0)=0$. Thus all second derivatives match. Continuity of the second derivatives on the two closed sides of $s=0$, together with these matching traces, shows that  $W\in C^2$ across $s=0$.

Let $S=\operatorname{diag}(1,\ldots,1,-1)$ reflect only the $s$ coordinate. For $s<0$,
\[
DW(z)=S\,DV(Sz),\qquad D^2W(z)=S\,D^2V(Sz)S.
\]
The orthogonal invariance of the Pucci operator implies that \eqref{eq:Vineq}  holds for $W$ if $s<0$. It holds on $s=0$ by continuity of $DW$ and $D^2W$. Therefore, for a sufficiently small $r_1>0$
\begin{equation}\label{eq:Whalfball}
\begin{cases}
\Mm_{\widehat\lambda,\widehat\Lambda}(D^2W)-\widehat K|DW|\le0
 &\text{in }B_{r_1}\cap\{z_1>0\},\\
W\ge0&\text{in }B_{r_1}\cap\{z_1>0\},\\
W=0&\text{on }B_{r_1}\cap\{z_1=0\}
\end{cases}
\end{equation}
(the set $s=0$, $z_1>0$, is now in the interior). The equality \eqref{eq:Hderivativezero} and $D'T(z',0)=0$ imply $W_{z_1}(0,0)=0$. By \eqref{eq:Whalfball}, the strong maximum principle and the Hopf lemma  we get $W\equiv0$, that is,  \(H\equiv0\). Hence \(h(x',t)=h(R'x',t)\), which implies \(u(Rx)=u(x)\) in a neighborhood of the corner point. The argument in Section 2 then gives global symmetry in this direction, and we are done.

\section{Proof of Theorem \ref{theo2} in the case $c_0=0$}\label{seccnul}

Now assume $u=|Du|=0$ on $\partial \Omega$. As we noted at the end of Section \ref{sect-movingplanes}, in this case $f(0)<0$. We also know that
all entries  of $D^2u(0)$ except the last one vanish: since \(Du=0\) on \(\partial\Omega\), differentiation along any tangent vector \(\tau\) gives \(D^2u(0)\tau=0\). Consequently, taking $\tau=e_1,\ldots,e_{n-1}$, by symmetry of the Hessian,
\[
M_0:=D^2u(0)=\kappa e_n\otimes e_n,
\]
where $0<-\Lambda^{-1}f(0) \le \kappa\le -\lambda^{-1}f(0)$ by (H2) and  $F(M_0,0)=-f(0)$.

Next we observe that the zero Dirichlet and Neumann conditions imply that for a fixed $\alpha>0$, the solution $u$ has a $C^{2,\alpha}$-Taylor bound on the boundary. Indeed, by a well-known argument (see for instance \cite{SS}), the structure bound \eqref{elip} implies that any difference quotient of $u$ is a subsolution (resp. supersolution) of a maximal (resp. minimal) operator with a right-hand side depending on the Lipschitz constant of $f$ and the $C^1$-norm of $u$, so by passage to the limit in the difference quotient, the same is valid for any partial derivative of $u$. Specifically, in the viscosity sense
\begin{equation*}
\Mm(D^2u_{x_i})-k|Du_{x_i}|\le l\|Du\|_{L^\infty(\Omega)},
\qquad
\Mp(D^2u_{x_i})+k|Du_{x_i}|\ge-l\|Du\|_{L^\infty(\Omega)}
\end{equation*}
in $\Omega$ and, thanks to the zero-gradient overdetermined condition,
\[
u_{x_i}=0\quad\text{on }\partial\Omega\quad\text{for every }i.
\]
By \cite[Theorem 1.1]{SS} and $u\in C^2(\overline{\Omega})$, there is $\alpha>0$ depending on $n,\lambda, \Lambda$, and $C>0$ depending on $n,\lambda, \Lambda$, $k,l$, $\|u\|_{C^1(\Omega)}$ and the $C^2$-norm of $\partial\Omega$, such that for $x\in\overline{\Omega}$ near the origin 
\begin{equation}
|Du(x)-D^2u(0)x|\le C|x|^{1+\alpha}.
\label{eq:gradient-expansion}
\end{equation}

By \eqref{eq:graph} the truncated cone
\begin{equation}
\mathcal C=\mathcal C_{\tau,r_0}=
\{x:x_1>\tau|x|,\; x_n>\tau|x|,\; |x|<r_0\}
\label{eq:narrow-cone}
\end{equation}
is in $\Sigma_0\cap\mathcal{O}$ for  sufficiently small $\tau,r_0>0$. Its reflection with respect to $T_0$ is in $\mathcal{O}$ too.  From \eqref{eq:gradient-expansion} $Du(tx) = tM_0x + O(t^{1+\alpha}|x|^{1+\alpha})$, $0\le t \le1$, $x\in\mathcal C$, and we can integrate  along segments
 $$u(x)=\int_0^1 Du(tx)\cdot x\,dt = (1/2)x^TM_0x + O(|x|^{2+\alpha}).
 $$
The same is valid for $x$ replaced by $Rx$, so the reflection difference $w(x) = u(\refl x) - u(x)$ satisfies (since $RM_0R=M_0$)
\begin{equation}\label{betabound}
0\le w(x)\le C|x|^{2+\alpha}\quad\mbox{in } \mathcal C_{\tau,r_0}.
\end{equation}\smallskip

The following lemma contains an important observation. It says that if two matrices are close to $M_0$, the difference of the values of $F$ at them admits a linear lower bound with a matrix $A$ whose entries $a_{in}$, $i<n$, are small.

\begin{lemma}
\label{lem:secant}
Let $\kappa>0$ and $M_0=\kappa e_n\otimes e_n$. For every $X,Y\in\mathcal S_n$ and $p\ge0$, there is a symmetric matrix $A=(a_{ij})$ satisfying
\begin{equation}\label{eq:exact-secant}
F(X,p)-F(Y,p)=\mathrm{tr}{(A(X-Y))},\qquad\qquad\lambda I\le A\le\Lambda I,
\end{equation}
\begin{equation}\label{eq:secant-mixed}
|a_{in}|\le 2\Lambda\kappa^{-1}
\max\{\norm{X-M_0},\norm{Y-M_0}\}, \quad 1\le i<n.
\end{equation}

\end{lemma}
\begin{proof}
Since $p$ is fixed we write $F(M)=F(M,p)$. Assume first that $F$ is $C^1$ in $M$. Since $F$ is rotationally invariant ($F$ depends only on the eigenvalues of $M$), for every symmetric $M$ the derivative matrix $D\!F(M)\in\mathcal S_n$ has the same principal directions as $M$, that is, $D\!F(M)$ and $M$ diagonalize in the same basis\footnote{if $M$ is diagonal, $B=D\!F(M)$, $H=e_i\otimes e_j+e_j\otimes e_i$, $i\not= j$, and $\hat R$ is the reflection in the $i$-th coordinate,  $\hat RH\hat R=-H$, so $F(M+sH)=F(M-sH)$, $s>0$, hence tr$(BH)=0$, that is, $b_{ij}=0$.} of $\R^n$. In particular, $D\!F(M)$ and $M$ commute.

Set $B=B_M=D\!F(M)$ and let $P$ be the projection matrix on $x_n=0$. Since for each $X,Y$, there is $M=tX+(1-t)Y$, $0\le t\le1$, such that $F(X)-F(Y) = \mathrm{tr}(B(X-Y))$, we need to evaluate $PBe_n=(a_{1n},\ldots,a_{n-1n},0)^T$. We have
\begin{align*}
\kappa PBe_n &= PBM_0e_n = PB(M_0-M)e_n + PBMe_n  \\
& = PB(M_0-M)e_n + P(M-M_0)Be_n,
\end{align*}
where we used $BM=MB$ and $PM_0=0$. Since $\|P\|=1$ and $\lambda I\le B\le \Lambda I$ by ellipticity, we conclude in  case $F$ is $C^1$ that for $i<n$
\[
|a_{in}|\le | PBe_n|\le 2\Lambda\kappa^{-1}\|M-M_0\|\le 2\Lambda\kappa^{-1}\max\{\norm{X-M_0},\norm{Y-M_0}\}.
\]

In the general case we smoothen the matrix variable of $F$ by convolution with some smooth matrix kernel which is also radial (that is, depending only on the Frobenius norm of its argument)
$$
F_\epsilon(M,p) =\int_{\mathcal S_n} F(M-A,p)\rho_\epsilon(A)\,dA.
$$
This preserves the ellipticity bounds, the Lipschitz constant $k$ and the rotational invariance. Then we already know that we can find a matrix $A_\epsilon$ depending on the fixed $F_\epsilon$, $X$, $Y$, $p$, $\epsilon$, such that \eqref{eq:exact-secant}-\eqref{eq:secant-mixed} hold for $F$ and $A$ replaced by $F_\epsilon$ and $A_\epsilon$. Since $A_\epsilon$ belongs to the compact set $\lambda I \le A_\epsilon\le \Lambda I$, we can extract a  convergent subsequence as $\epsilon\to0$, whose limit has the required properties since the mollified operators $F_\epsilon$ converge locally uniformly to $F$.
\end{proof}

\begin{remark} We do not claim that any $A$ for which \eqref{eq:exact-secant} holds has the property \eqref{eq:secant-mixed}. We note also that we will not need to make a continuous or measurable selection of $A$ as $X$, $Y$, $p$ vary.
\end{remark}

By Lemma \ref{lem:secant}, for any  fixed $x_0\in \Sigma_0\cap \mathcal{O}$ the reflection difference $w(x) = u(\refl x) - u(x)$ satisfies
\begin{equation}\label{eq:forwnul}
\mathrm{tr}(AD^2w(x_0)) + bDw(x_0) -lw(x_0)= -(c+l)w(x_0) \le0,
 \end{equation}
 for some $\lambda I \le A\le \Lambda I$, $|b|\le k$, $|c|\le l$ ($A,b,c$ depend on $x_0$), with
 \begin{equation}\label{eq:fora1n}
 a_{1n}\to 0\quad\mbox{ as }\; x_0\to0.
 \end{equation}
  Indeed, if
 $$
 X= D^2v(x_0) = RD^2u(Rx_0)R, \quad Y=D^2u(x_0), \quad P=RDu(Rx_0), \quad Q=Du(x_0),
 $$
  we write $p=|P|$, $q=|Q|$, and split
 $$
 F(X,p)-F(Y,q) = F(X,p)-F(Y,p)\: + \: F(Y,p)-F(Y,q)\,;
 $$
 the first difference is the one considered in Lemma \ref{lem:secant}, while
 $$
 F(Y,p)-F(Y,q) = b(P-Q) = bDw(x_0), \quad b = \begin{cases}
\displaystyle\frac{(F(Y,p)-F(Y,q))(P+Q)}{p^2-q^2},&p\not=q,\\[5pt]
0,&p=q.
\end{cases}
 $$
 and we can of course take $c=(f(u(Rx_0))-f(u(x_0)))/(u(Rx_0)-u(x_0))$ if $w(x_0)\not=0$ and $c=0$ otherwise.

 Next, we will show that \eqref{eq:fora1n} allows us to construct a homogeneous barrier, namely a subsolution of the operator in \eqref{eq:forwnul} in the cone $\mathcal{C}$ from \eqref{eq:narrow-cone}, with homogeneity exponent arbitrarily close to two.

 For $\gamma>1$ and a small $\tau$,  $r=|x|>0$, set
\[
s=s(x)=x_1-\tau r,\qquad t=t(x)=x_n-\tau r,\qquad \Phi(x)=(st)^\gamma.
\]
Let us compute the derivatives of $\Phi$ in $\{s>0,\ t>0\}$. With $e_r=x/r$,
\[
Ds=e_1-\tau e_r,\quad Dt=e_n-\tau e_r,
\qquad D^2s=D^2t=-\frac\tau r(I-e_r\otimes e_r),
\]
and straightforward differentiation gives
\begin{align}
D\Phi &= \gamma s^{\gamma-1}t^{\gamma-1}(tDs + sDt),\\
\frac{D^2\Phi}{\gamma\Phi}
={}&(\gamma-1)\left(\frac{Ds\otimes Ds}{s^2}+\frac{Dt\otimes Dt}{t^2}\right)\notag\\
&+\frac\gamma{st}(Ds\otimes Dt+Dt\otimes Ds)
+\frac{D^2s}{s}+\frac{D^2t}{t}.
\label{eq:barrier-hessian}
\end{align}

Suppose $A$ is a real symmetric matrix such that  $\lambda I\le A\le\Lambda I$ and $|a_{1n}|\le\zeta$. Then for $x,y\in \R^n$ we have tr$(A\,x\otimes y)= y\cdot Ax=x\cdot Ay$,
\[
Ds\cdot A Ds\ge\lambda|Ds|^2\ge\lambda(1-\tau)^2,
\qquad Dt\cdot A Dt\ge\lambda|Dt|^2\ge\lambda(1-\tau)^2.
\]
Also,
\[
Ds\cdot A Dt
=a_{1n}-\tau e_1\cdot Ae_r-\tau e_r\cdot Ae_n+\tau^2e_r\cdot Ae_r,
\]
and hence, for $\tau\le1$,
\[
|Ds\cdot A Dt|\le\zeta+3\Lambda\tau.
\]
Furthermore,
\[
\mathrm{tr}(AD^2s)=\mathrm{tr}(AD^2t)
=-\frac\tau r\bigl(\tr A-e_r\cdot Ae_r\bigr)
\ge-\frac{n\Lambda\tau}{r}.
\]
Since $0<s,t\le r$, we have
$2/(st)\le 1/s^2+1/t^2$,
$1/(rs)\le 1/s^2$, $1/(rt)\le 1/t^2$.
Combining these bounds in \eqref{eq:barrier-hessian} proves
\begin{equation}
\mathrm{tr}(AD^2\Phi)\ge\gamma K(s^{-2}+t^{-2})\Phi,
\label{eq:barrier-principal}
\end{equation}
where
\begin{equation}
K=(\gamma-1)\lambda(1-\tau)^2
-\gamma(\zeta+3\Lambda\tau)-n\Lambda\tau.
\label{eq:barrier-K}
\end{equation}
For every fixed $\gamma>1$, first choosing $\tau>0$ small and then $\zeta>0$ small makes $K>0$.

Next, the gradient of $\Phi$ is such that
\begin{equation*}
|D\Phi|\le\gamma(1+\tau)(s^{-1}+t^{-1})\Phi
\le\gamma(1+\tau)r(s^{-2}+t^{-2})\Phi,
\end{equation*}
hence for $|b|\le k$ and the proper operator
\[
\mathcal L\psi=\mathrm{tr}(AD^2\psi)+b\cdot D\psi-l\psi,
\]
we obtain
\begin{equation}
\mathcal L\Phi\ge[\gamma\bigl(K-k(1+\tau)r\bigr)(s^{-2}+t^{-2})-l]\Phi.
\label{eq:barrier-lower-order}
\end{equation}
Choosing $r_0>0$ so that
\begin{equation}
k(1+\tau)r_0\le K/2,\qquad
lr_0^2\le \gamma K/2,
\label{eq:lower-order-radius}
\end{equation}
since $s^{-2}+t^{-2}\ge2r^{-2}$, these choices imply
\begin{equation}
\mathcal L\Phi\ge\frac{\gamma K}{2r^2}\Phi>0
\quad\text{in }\mathcal C_{\tau, r_0}.
\label{eq:strict-barrier}
\end{equation}

To summarize, taking $\alpha$ from \eqref{eq:gradient-expansion}, we  set
\begin{equation}
\gamma=1+\frac\alpha4,\qquad 2\gamma=2+\frac\alpha2,
\label{eq:gamma-choice}
\end{equation}
then choose $\tau>0$ and $\zeta>0$ small enough to make \eqref{eq:barrier-K} positive, and then  decrease $r_0$ until all of the following hold:
\begin{enumerate}
\item The cone $\mathcal C_{\tau, r_0}$ from \eqref{eq:narrow-cone} is such that $\overline{\mathcal C_{\tau, r_0}}\setminus\{0\}$  and its reflection lie in $\Omega$;
\item The upper estimate $|w(x)|\le C r^{2+\alpha}$ holds in the cone $\mathcal C_{\tau, r_0}$ (recall \eqref{betabound});
\item By  continuity of the Hessian $\|D^2u(y)-M_0\|\le (\kappa\zeta)/(4\Lambda)$ for $y\in \overline{\Omega}\cap B_{r_0}$, so that the  matrices given by Lemma \ref{lem:secant} in \eqref{eq:forwnul} satisfy $|a_{1n}|\le\zeta$;
\item The restrictions \eqref{eq:lower-order-radius} hold.
\end{enumerate}

 By the strong maximum principle either $w\equiv0$ or $w>0$ in the relevant connected component of $\Sigma_0$ containing the cone $\mathcal C_{\tau, r_0}$. Assume the latter.
Since $w>0$ in the compact set
$\{x:|x|=r_0,\ x_1\ge\tau r_0,\ x_n\ge\tau r_0\}$,
we can choose $d>0$ such that $d\Phi\le w$ on it. On the lateral conical boundary, $\Phi=0$ and $w\ge0$.

Hence if $w-d\Phi$ were negative somewhere in $\mathcal C_{\tau,r_0}$, it would attain a negative minimum at an interior point $x_0$. At that single point choose the  matrix $A$ and drift $b$ as in \eqref{eq:forwnul}. Then
\[
D(w-d\Phi)(x_0)=0,\qquad D^2(w-d\Phi)(x_0)\ge0.
\]
Ellipticity and the sign of the zero-order term give
$
\mathcal L(w-d\Phi)(x_0)\ge0.
$
On the other hand, \eqref{eq:forwnul} and \eqref{eq:strict-barrier} give
\[
\mathcal L(w-d\Phi)(x_0)\le-d\mathcal L\Phi(x_0)<0,
\]
which is impossible. Hence
\begin{equation}
w\ge d\Phi\quad\text{in }\mathcal C_{\tau,r_0}.
\label{eq:cone-comparison}
\end{equation}
This yields the contradiction
\[
0<c_1r^{2+\alpha/2}\le w(r(e_1+e_n))\le C_1 r^{2+\alpha}
\]
for sufficiently small $r>0$. Hence $w \equiv0$  in the component of $\Sigma_0$ containing the cone $\mathcal C_{\tau, r_0}$, and Section \ref{sect-movingplanes} then gives symmetry.

\begin{remark}
The argument in the last part of the above proof essentially shows that if $w$ is a supersolution of the uniformly elliptic inequality 
\begin{align*}
\operatorname{tr}(AD^2w)-k|Dw|-lw&\leq0,\qquad \lambda I\leq A(x)\leq\Lambda I,\\
w(0)=0,\quad w&>0,
\end{align*}
in a neighborhood of the origin in the quarter-space $\{x_1>0, x_n>0\}$, and we have (as implied in our argument by  Lemma \ref{lem:secant})
\begin{equation}\label{ato0}
a_{1n}(x)\to0\quad\text{as }x\to0,
\end{equation}
then for each $\epsilon>0$ there exist $c_\epsilon, r_\epsilon>0$ such that 
\[
w(r(e_1+e_n))\ge c_\epsilon|r|^{2+\epsilon}\qquad\mbox{for }\; 0<r<r_\epsilon.
\]
One may wonder whether \eqref{ato0} is sufficient for the conclusion of the original Serrin corner lemma, namely $w(r(e_1+e_n))\ge c|r|^{2}$ for small $r>0$. Note that Serrin proved the latter under the stronger assumption $
|a_{1j}(x)|\le Cx_1$ for $j>1$
(see \cite[Lemma 2]{Se}, as well as \cite[Lemma 4]{Koh} and its proof). The following example shows \eqref{ato0} is not sufficient for the stronger Serrin's conclusion. 

In $B_{1/2}\cap\{x_1>0,\,x_n>0\}$ set
\[
w(x)=\frac{x_1x_n}{L(x)},\qquad L=L(x)=\log(1/|x|),\qquad w(0)=0.
\]
Writing $E=e_1\otimes e_n+e_n\otimes e_1$, we have
$D^2w=L^{-1}E+O(L^{-2})$. Thus $w$ is $C^2$ at the origin,
with $Dw(0)=0$ and $D^2w(0)=0$. Moreover,
\[
w_{1n}:=\frac{\partial^2 w}{\partial x_1\partial x_n} = \frac1L+O(L^{-2}), \qquad
\Delta w
=\frac{x_1x_n}{|x|^2}
\left(\frac{n+2}{L^2}+\frac2{L^3}\right).
\]
Hence, setting
 $a(x)=-\frac{\Delta w}{2w_{1n}}\to 0$ as $|x|\to0$ and $
A(x)=I+a(x)E$, \(A(x)\) is uniformly elliptic near the origin and 
\[
\operatorname{tr}(A(x)D^2w)=0,\qquad
a_{1n}(x)=O(L^{-1})\longrightarrow0\quad\mbox{as } |x|\to0.
\]
However for each $\epsilon>0$
\[
\frac{w(r(e_1+e_n))}{r^{2+\epsilon}}
\longrightarrow+\infty\quad\mbox{and}\quad  \frac{w(r(e_1+e_n))}{r^2}
=\frac1{\log(1/(\sqrt2r))}
\longrightarrow0\quad\mbox{as }\;r\to0.
\]

Thus the  additional \(C^{2,\alpha}\) estimate \eqref{betabound} which comes from the zero-gradient boundary condition and the boundary $C^{1,\alpha}$ estimate is  essential to our argument. 
\end{remark}

\section{Appendix}

In this appendix we give the proof of Proposition \ref{mapT}, which was postponed in order not to interrupt the main line of the argument.

Let $r_0$ be the number from Proposition \ref{eqforH}. Multiply $\beta(z')$ by a smooth radial cutoff supported inside $\{|z'|<r_0\}$  and equal to one on $\{|z'|<r_0/2\}$, then extend $\beta$ by zero to $\R^{n-1}$. This gives a compactly supported $C^1$ field (still denoted by $\beta$) defined on~$\R^{n-1}$ and such that
\begin{equation}\label{eq:betarefl}
\beta(\reflp z')=\reflp\beta(z').
\end{equation}
 The compactly supported $C^1$ extension of $\beta$ has a bounded, uniformly continuous derivative on~$\R^{n-1}$. Set
\[
\omega(r)=\sup_{|x'-y'|\le r}|D\beta(x')-D\beta(y')|.
\]
Then $\omega(r)\to0$ as $r\downarrow0$ and $ \omega(r)\le2\norm{D\beta}_\infty.$

Write $d=n-1$, so that $z'\in\R^d$ and $\beta:\R^d\to\R^d$.
Choose a nonnegative radial $C^\infty$ mollifier $\eta$, supported in the unit ball of $\R^d$, with integral one. For $\sigma>0$, define
\begin{equation}\label{eq:betamoll}
\beta_\sigma(z')=\int_{\R^d}\eta(\xi)\beta(z'-\sigma\xi)\,d\xi =\int_{\R^d}\eta_\sigma(z'-y')\beta(y')\,dy', \quad
\eta_\sigma(w)=\sigma^{-d}\eta(w/\sigma).
\end{equation}
Since $\eta$ is radial, for all $i\in\{1,\ldots,d\}$
\begin{equation}\label{firstmoment}
\int_{\R^d} \xi_i\,\eta(\xi)\,d\xi =0.
\end{equation}

In what follows the letter $C$ denotes constants depending only on $d$ and the fixed mollifier $\eta$, but not on $\sigma$, $z'$, and $\beta$.  Taylor's formula at first order gives for $\xi\in \mathrm{supp}\eta$
\begin{equation}\label{taylor}
|\beta(z'-\sigma\xi)-\beta(z')+\sigma D\beta(z')\xi|
\le\sigma|\xi|\omega(\sigma).
\end{equation}
After multiplication by $\eta$ and integration we obtain 
\begin{equation}\label{eq:moll0}
|\beta_\sigma-\beta|\le C\sigma\omega(\sigma),
\qquad |D'\beta_\sigma-D\beta|\le C\omega(\sigma)
\end{equation}
(since  $
D'\beta_\sigma-D\beta
=\int\eta(\xi)
\big[D\beta(z'-\sigma\xi)-D\beta(z')\big]\,d\xi
$). Moreover, differentiating in $\sigma$ and using \eqref{firstmoment},
\[
\partial_\sigma\beta_\sigma(z')
=-\int\eta(\xi)[D\beta(z'-\sigma\xi)-D\beta(z')]\,\xi\,d\xi,\qquad\mbox{hence}
\]
\begin{equation}\label{eq:moll1}
|\partial_\sigma\beta_\sigma|\le C\omega(\sigma).
\end{equation}

To differentiate a second time, use the second integral in \eqref{eq:betamoll}. Defining the two smooth and compactly supported functions
\[
\kappa(\xi)=-d\eta(\xi)-\xi\cdot D\eta(\xi),
\qquad
\ell(\xi)=-(d+1)\kappa(\xi)-\xi\cdot D\kappa(\xi),
\]
the product and chain rules give for $\eta_\sigma$ defined in \eqref{eq:betamoll}
\begin{align*}
\partial_\sigma\eta_\sigma(w)
&=\sigma^{-d-1}\kappa(w/\sigma),\qquad\qquad \partial_\sigma^2\eta_\sigma(w)
=\sigma^{-d-2}\ell(w/\sigma),\\
\partial_{w_iw_j}\eta_\sigma(w)
&=\sigma^{-d-2}(\partial_{ij}\eta)(w/\sigma),\qquad
\partial_{w_i}\partial_\sigma\eta_\sigma(w)
=\sigma^{-d-2}(\partial_i\kappa)(w/\sigma).
\end{align*}

Let $K_\sigma$ denote any one of the last three (second-derivative) kernels. Each is supported in $\{|w|\le\sigma\}$ and has the form
\[
K_\sigma(w)=\sigma^{-d-2}K(w/\sigma),
\qquad K\in\{\partial_{ij}\eta,\partial_i\kappa,\ell\}.
\]
Changing variables $w=\sigma\xi$ proves the precise scaling
\begin{equation}\label{eq:kernelLone}
\int_{\R^d}|K_\sigma(w)|\,dw
=\sigma^{-2}\int_{\R^d}|K(\xi)|\,d\xi
\le C\sigma^{-2}.
\end{equation}

Furthermore, observe that the convolution reproduces every affine function $a+Ly'$:
\[
\int\eta_\sigma(z'-y')(a+Ly')\,dy'=\int_{\R^d}\eta(\xi)(a+L(z'-\sigma\xi))\,d\xi =a+Lz'.
\]
The right-hand side is affine in $z'$ and independent of $\sigma$, so its second derivatives with respect to $(z',\sigma)$ are zero. In other words, if $\beta$ is affine, all second derivatives in $(z',\sigma)$ of $\beta_\sigma(z')$  vanish.

Now take any second derivative $\mathcal D^2\in\{\partial_{z_i z_j},\partial_{z_i}\partial_\sigma,\partial_\sigma^2\}$, with its corresponding kernel $K_\sigma$. First differentiate the convolution \eqref{eq:betamoll}, and then subtract the  first-order Taylor polynomial of $\beta$ at the fixed  $z'$ (that polynomial integrates to zero, as we just noted). Thus
\begin{equation*}
\mathcal D^2\beta_\sigma(z')
=\int K_\sigma(w)\beta(z'-w)\,dw
=\int K_\sigma(w)
\bigl[\beta(z'-w)-\beta(z')+D\beta(z')w\bigr]\,dw.
\end{equation*}
 Combining this with \eqref{taylor} and \eqref{eq:kernelLone} yields
\begin{equation}\label{eq:mollhigher}
|\mathcal D^2\beta_\sigma(z')|
\le \sigma\omega(\sigma)\,C\sigma^{-2}
=C\frac{\omega(\sigma)}{\sigma}, \qquad\mbox{hence }\quad |D_{(z',\sigma)}^2\beta_\sigma(z')|
\le C\frac{\omega(\sigma)}{\sigma}.
\end{equation}
The right-hand side need not remain bounded as $\sigma\downarrow0$. The construction requires bounded second derivatives of $s\beta_{|s|}$, not of $\beta_\sigma$ itself.

Define now
\begin{equation}\label{eq:Tregular}
T(z',s)=s\beta_{|s|}(z')\quad(s\ne0),
\qquad T(z',0)=0.
\end{equation}
For $s\ne0$, put $\sigma=|s|$ and $\varepsilon=\operatorname{sgn}s$, so that $s=\varepsilon\sigma$ and $\partial_s\sigma=\varepsilon$. Then, for $s\ne0$,
\begin{equation}
D'T=sD'\beta_\sigma,\qquad
T_s=\beta_\sigma+s\varepsilon\partial_\sigma\beta_\sigma
=\beta_\sigma+\sigma\partial_\sigma\beta_\sigma,
\end{equation}
and, for either sign of $s$,
\begin{equation}
D'^2T=sD'^2\beta_\sigma,\qquad
D'T_s=D'\beta_\sigma+\sigma\partial_\sigma D'\beta_\sigma,\qquad
T_{ss}=\varepsilon\bigl(2\partial_\sigma\beta_\sigma
+\sigma\partial_\sigma^2\beta_\sigma\bigr).
\label{eq:Tderivativesbothsides}
\end{equation}

Equations \eqref{eq:moll0}--\eqref{eq:mollhigher} then yield the following useful collection of bounds, all of which are uniform in $z'$:
\begin{align}
|T-s\beta(z')|\le C\sigma^2\omega(\sigma),\qquad
|D'T-sD\beta(z')|&\le C\sigma\omega(\sigma),\qquad
|T_s-\beta(z')|\le C\sigma\omega(\sigma),\notag\\
|D'^2T|\le C\omega(\sigma),\qquad
|D'T_s-D\beta(z')|&\le C\omega(\sigma),\qquad
|T_{ss}|\le C\omega(\sigma).\label{eq:Tquantitativetraces}
\end{align}
(note the singular factor $\sigma^{-1}$ in \eqref{eq:mollhigher} cancels).

Next we compute directly the derivatives of $T$  at $s=0$.
Since $T(z',0)=0$ identically, its first and second tangential derivatives at $s=0$ are zero. Its normal derivative exists because as $s\to0$
\[
\frac{T(z',s)-T(z',0)}s=\beta_{|s|}(z')\longrightarrow\beta(z').
\]
Hence $T_s(z',0)=\beta(z')$ for $|z'|<r_0/2$ (where the cutoff is one), and tangential differentiation gives $D'T_s(z',0)=D\beta(z')$. The mixed derivative in the other order also exists since $\beta$ is $C^1$:
\[
\frac{D'T(z',s)-D'T(z',0)}s
=D'\beta_{|s|}(z')\longrightarrow D\beta(z').
\]
Finally, using $T_s(z',0)=\beta(z')$ and  \eqref{eq:Tquantitativetraces},
\[
\left|\frac{T_s(z',s)-T_s(z',0)}s\right|
\le C\omega(|s|)\longrightarrow0.
\]
Thus $T_{ss}(z',0)=0$. We have established all the trace identities
\begin{equation}\label{eq:Ttraces2}
\begin{gathered}
T(z',0)=0,\quad D'T(z',0)=0,\quad T_s(z',0)=\beta(z'),\\
D'^2T(z',0)=0,\quad D'T_s(z',0)=D\beta(z'),\quad T_{ss}(z',0)=0.
\end{gathered}
\end{equation}
The first-derivative formulas for $T$ and the first three formulas in \eqref{eq:Tquantitativetraces} also show that the first derivatives are jointly continuous across $s=0$, so $T$ is $C^1$ around $s=0$.

It remains to bound the full Hessian of $T$ and to prove its joint continuity when both $z'$ and $s$ vary. Fix a point $(z'_0,0)$. The pure tangential second derivatives of $T$ and \(T_{ss}\) tend to zero by \eqref{eq:Tquantitativetraces}. For the mixed derivative $D'T_s$, the triangle inequality gives
\begin{align*}
|D'T_s(z',s)-D\beta(z'_0)|
&\le |D'T_s(z',s)-D\beta(z')|
+|D\beta(z')-D\beta(z'_0)|\\
&\le C\omega(|s|)+\omega(|z'-z'_0|),
\end{align*}
by \eqref{eq:Tquantitativetraces}. In terms of the full array of second derivatives of the vector-valued function~$T$, these estimates give
\begin{equation}\label{eq:Tjointcontinuity}
|D^2T(z',s)-D^2T(z'_0,0)|
\le C\bigl[\omega(|s|)+\omega(|z'-z'_0|)\bigr].
\end{equation}
For $s=0$ the same conclusion follows directly from \eqref{eq:Ttraces2}. So all second partial derivatives of $T$ exist and are jointly continuous. Hence $T\in C^2$ across $s=0$.

Also, for $|s|\le r$, the formulas \eqref{eq:Tregular}-\eqref{eq:Ttraces2} above, the inequality $\omega\le2\norm{D\beta}_\infty$, and averaging with the nonnegative kernel give the inequalities
\begin{equation*}
\norm{T}_\infty\le r\norm{\beta}_\infty,\qquad
\norm{DT}_\infty\le C\bigl(\norm{\beta}_\infty+r\norm{D\beta}_\infty\bigr),\qquad
\norm{D^2T}_\infty\le C\norm{D\beta}_\infty,
\end{equation*}
which are  needed for the  coordinate change in Section~\ref{seccpos}.

Finally, by \eqref{eq:betarefl} and \eqref{eq:betamoll} we get
$\beta_\sigma(\reflp z')=\reflp\beta_\sigma(z'), $
so $(\beta_\sigma)_1(z')=0$ if $z_1=0$, and since
\[
\norm{D'\beta_\sigma}_\infty\le\norm{D\beta}_\infty,
\quad\mbox{ we get }\quad |(\beta_\sigma)_1(z')|\le\norm{D\beta}_\infty |z_1|.
\]
Hence for $|s|\norm{D\beta}_\infty<1/2$ we have
$
|T_1(z',s)|\le (1/2)|z_1|.
$
\bigskip

\noindent{\bf AI Statement}.  ChatGPT (OpenAI) was used during the development and revision of this paper to check and improve the computations, the arguments and the presentation, and to identify relevant references. The author  carefully reviewed and verified all AI-suggested output which was accepted, and recast it according to his own standards of clarity. The final manuscript reflects the author's own analysis and scientific judgement.

\bibliographystyle{plain}
\bibliography{overdet}

\begin{thebibliography}{10}

\bibitem{ABBM}
Virginia Agostiniani, Chiara Bernardini, Stefano Borghini, and Lorenzo
  Mazzieri.
\newblock On the {S}errin problem for ring-shaped domains: the
  {$n$}-dimensional case.
\newblock {\em J. Geom. Anal.}, 36(4):Paper No. 139, 24, 2026.

\bibitem{BN}
H.~Berestycki and L.~Nirenberg.
\newblock On the method of moving planes and the sliding method.
\newblock {\em Bol. Soc. Brasil. Mat. (N.S.)}, 22(1):1--37, 1991.

\bibitem{BF}
Nicolas Beuvin and Alberto Farina.
\newblock Serrin's overdetermined problems on epigraphs.
\newblock {\em Math. Ann.}, 396(2):Paper No. 28, 47, 2026.

\bibitem{BD}
I.~Birindelli and F.~Demengel.
\newblock Overdetermined problems for some fully non linear operators.
\newblock {\em Comm. Partial Differential Equations}, 38(4):608--628, 2013.

\bibitem{BLP}
Isabeau Birindelli, Fabiana Leoni, and Filomena Pacella.
\newblock Symmetry and spectral properties for viscosity solutions of fully
  nonlinear equations.
\newblock {\em J. Math. Pures Appl. (9)}, 107(4):409--428, 2017.

\bibitem{BNST}
B.~Brandolini, C.~Nitsch, P.~Salani, and C.~Trombetti.
\newblock Serrin-type overdetermined problems: an alternative proof.
\newblock {\em Arch. Ration. Mech. Anal.}, 190(2):267--280, 2008.

\bibitem{Br}
F.~Brock.
\newblock Symmetry for a general class of overdetermined elliptic problems.
\newblock {\em NoDEA Nonlinear Differential Equations Appl.}, 23(3):Art. 36,
  16, 2016.

\bibitem{BK}
Giuseppe Buttazzo and Bernd Kawohl.
\newblock Overdetermined boundary value problems for the
  {$\infty$}-{L}aplacian.
\newblock {\em Int. Math. Res. Not. IMRN}, 2011(2):237--247, 2011.

\bibitem{CIP}
Paolo Caldiroli, Alessandro Iacopetti, and Filomena Pacella.
\newblock A shape optimization problem in cylinders and related overdetermined
  problems.
\newblock {\em J. Funct. Anal.}, 289(12):Paper No. 111157, 2025.

\bibitem{CV}
Matteo Carducci and Bozhidar Velichkov.
\newblock Existence and regularity in the fully nonlinear one-phase free
  boundary problem.
\newblock {\em SIAM J. Math. Anal.}, 58(5):4772--4813, 2026.

\bibitem{Cav}
Lorenzo Cavallina.
\newblock Why are the solutions to overdetermined problems usually ``as
  symmetric as possible''?
\newblock {\em J. Geom. Anal.}, 34(1):Paper No. 26, 22, 2024.

\bibitem{CH}
Mourad Choulli and Antoine Henrot.
\newblock Use of the domain derivative to prove symmetry results in partial
  differential equations.
\newblock {\em Math. Nachr.}, 192:91--103, 1998.

\bibitem{CS}
Andrea Cianchi and Paolo Salani.
\newblock Overdetermined anisotropic elliptic problems.
\newblock {\em Math. Ann.}, 345(4):859--881, 2009.

\bibitem{CS2}
Andrea Cianchi and Paolo Salani.
\newblock Wulff shape symmetry of solutions to overdetermined problems for
  {F}insler {M}onge-{A}mp\`ere equations.
\newblock {\em J. Funct. Anal.}, 285(9):Paper No. 110091, 21, 2023.

\bibitem{CDP}
Giulio Ciraolo, Serena Dipierro, Giorgio Poggesi, Luigi Pollastro, and Enrico
  Valdinoci.
\newblock Symmetry and quantitative stability for the parallel surface
  fractional torsion problem.
\newblock {\em Trans. Amer. Math. Soc.}, 376(5):3515--3540, 2023.

\bibitem{CMV}
Giulio Ciraolo, Rolando Magnanini, and Vincenzo Vespri.
\newblock H\"older stability for {S}errin's overdetermined problem.
\newblock {\em Ann. Mat. Pura Appl. (4)}, 195(4):1333--1345, 2016.

\bibitem{CR}
Giulio Ciraolo and Alberto Roncoroni.
\newblock Serrin's type overdetermined problems in convex cones.
\newblock {\em Calc. Var. Partial Differential Equations}, 59(1):Paper No. 28,
  21, 2020.

\bibitem{CEW}
Adrian Constantin, Mats Ehrnstr\"om, and Erik Wahl\'en.
\newblock Symmetry of steady periodic gravity water waves with vorticity.
\newblock {\em Duke Math. J.}, 140(3):591--603, 2007.

\bibitem{dLS}
Francesca Da~Lio and Boyan Sirakov.
\newblock Symmetry results for viscosity solutions of fully nonlinear uniformly
  elliptic equations.
\newblock {\em J. Eur. Math. Soc. (JEMS)}, 9(2):317--330, 2007.

\bibitem{DPW}
Manuel Del~Pino, Frank Pacard, and Juncheng Wei.
\newblock Serrin's overdetermined problem and constant mean curvature surfaces.
\newblock {\em Duke Math. J.}, 164(14):2643--2722, 2015.

\bibitem{En}
Cristian Enache.
\newblock Maximum principles and symmetry results for a class of fully
  nonlinear elliptic {PDE}s.
\newblock {\em NoDEA Nonlinear Differential Equations Appl.}, 17(5):591--600,
  2010.

\bibitem{ES}
Cristian Enache and Shigeru Sakaguchi.
\newblock Some fully nonlinear elliptic boundary value problems with
  ellipsoidal free boundaries.
\newblock {\em Math. Nachr.}, 284(14-15):1872--1879, 2011.

\bibitem{EFRS}
Alberto Enciso, Antonio~J. Fern\'andez, David Ruiz, and Pieralberto Sicbaldi.
\newblock A {S}chiffer-type problem for annuli with applications to stationary
  planar {E}uler flows.
\newblock {\em Duke Math. J.}, 174(6):1151--1208, 2025.

\bibitem{EHR}
Alberto Enciso, Pablo Hidalgo-Palencia, and Xavier Ros-Oton.
\newblock Positive solutions to general semilinear overdetermined boundary
  problems.
\newblock {\em Adv. Math.}, 505:Paper No. 111313, 62, 2026.

\bibitem{FJ}
Mouhamed~Moustapha Fall and Sven Jarohs.
\newblock Overdetermined problems with fractional {L}aplacian.
\newblock {\em ESAIM Control Optim. Calc. Var.}, 21(4):924--938, 2015.

\bibitem{FK}
A.~Farina and B.~Kawohl.
\newblock Remarks on an overdetermined boundary value problem.
\newblock {\em Calc. Var. Partial Differential Equations}, 31(3):351--357,
  2008.

\bibitem{FV1}
Alberto Farina and Enrico Valdinoci.
\newblock Flattening results for elliptic {PDE}s in unbounded domains with
  applications to overdetermined problems.
\newblock {\em Arch. Ration. Mech. Anal.}, 195(3):1025--1058, 2010.

\bibitem{FV2}
Alberto Farina and Enrico Valdinoci.
\newblock Overdetermined problems in unbounded domains with {L}ipschitz
  singularities.
\newblock {\em Rev. Mat. Iberoam.}, 26(3):965--974, 2010.

\bibitem{Fol}
Juraj F\"oldes.
\newblock On {S}errin's symmetry result in nonsmooth domains and its
  applications.
\newblock {\em Adv. Differential Equations}, 18(5-6):523--548, 2013.

\bibitem{FG}
Ilaria Fragal{\`a} and Filippo Gazzola.
\newblock Partially overdetermined elliptic boundary value problems.
\newblock {\em J. Differential Equations}, 245(5):1299--1322, 2008.

\bibitem{FGK}
Ilaria Fragal{\`a}, Filippo Gazzola, and Bernd Kawohl.
\newblock Overdetermined problems with possibly degenerate ellipticity, a
  geometric approach.
\newblock {\em Math. Z.}, 254(1):117--132, 2006.

\bibitem{GM}
Jos\'e{}~A. G\'alvez and Pablo Mira.
\newblock Serrin's overdetermined problem for fully nonlinear nonelliptic
  equations.
\newblock {\em Anal. PDE}, 14(5):1429--1442, 2021.

\bibitem{GMY}
Shanze Gao, Hui Ma, and Mingxuan Yang.
\newblock Overdetermined problems for fully nonlinear equations with constant
  {D}irichlet boundary conditions in space forms.
\newblock {\em Calc. Var. Partial Differential Equations}, 62(6):Paper No. 183,
  19, 2023.

\bibitem{GL}
Nicola Garofalo and John~L. Lewis.
\newblock A symmetry result related to some overdetermined boundary value
  problems.
\newblock {\em Amer. J. Math.}, 111(1):9--33, 1989.

\bibitem{GV}
Nicola Garofalo and Dimiter Vassilev.
\newblock Overdetermined fractional {S}errin problem.
\newblock {\em Adv. Calc. Var.}, 19(3):451--465, 2026.

\bibitem{HHP}
Laurent Hauswirth, Fr{\'e}d{\'e}ric H{\'e}lein, and Frank Pacard.
\newblock On an overdetermined elliptic problem.
\newblock {\em Pacific J. Math.}, 250(2):319--334, 2011.

\bibitem{Hur}
Vera~Mikyoung Hur.
\newblock Symmetry of steady periodic water waves with vorticity.
\newblock {\em Philos. Trans. R. Soc. Lond. Ser. A Math. Phys. Eng. Sci.},
  365(1858):2203--2214, 2007.

\bibitem{KS}
Nikola Kamburov and Luciano Sciaraffia.
\newblock Nontrivial solutions to {S}errin's problem in annular domains.
\newblock {\em Ann. Inst. H. Poincar\'e{} C Anal. Non Lin\'eaire}, 38(1):1--22,
  2021.

\bibitem{KN}
D.~Kinderlehrer and L.~Nirenberg.
\newblock Regularity in free boundary problems.
\newblock {\em Ann. Scuola Norm. Sup. Pisa Cl. Sci. (4)}, 4(2):373--391, 1977.

\bibitem{Koh}
Atsuhito Kohda.
\newblock On {S}errin's boundary point lemma at a corner.
\newblock {\em J. Math. Tokushima Univ.}, 17:21--25, 1983.

\bibitem{Li}
Congming Li.
\newblock Monotonicity and symmetry of solutions of fully nonlinear elliptic
  equations on bounded domains.
\newblock {\em Comm. Partial Differential Equations}, 16(2-3):491--526, 1991.

\bibitem{LWZ}
Yuanyuan Lian, Lihe Wang, and Kai Zhang.
\newblock Pointwise {regularity} for {fully} {nonlinear} {elliptic} {equations}
  in {general} {forms}.
\newblock Preprint, {arXiv}:2012.00324v3 [math.{AP}], 2026.

\bibitem{Lie}
Gary~M. Lieberman.
\newblock Regularized distance and its applications.
\newblock {\em Pacific J. Math.}, 117(2):329--352, 1985.

\bibitem{MS}
Rolando Magnanini and Shigeru Sakaguchi.
\newblock Matzoh ball soup: heat conductors with a stationary isothermic
  surface.
\newblock {\em Ann. of Math. (2)}, 156(3):931--946, 2002.

\bibitem{Mat}
Bogdan-Vasile Matioc.
\newblock A characterization of the symmetric steady water waves in terms of
  the underlying flow.
\newblock {\em Discrete Contin. Dyn. Syst.}, 34(8):3125--3133, 2014.

\bibitem{Mir}
Pablo Mira.
\newblock Overdetermined elliptic problems in topological disks.
\newblock {\em J. Differential Equations}, 264(11):6994--7005, 2018.

\bibitem{NT}
C.~Nitsch and C.~Trombetti.
\newblock The classical overdetermined {S}errin problem.
\newblock {\em Complex Var. Elliptic Equ.}, 63(7-8):1107--1122, 2018.

\bibitem{PT}
Filomena Pacella and Giulio Tralli.
\newblock Overdetermined problems and constant mean curvature surfaces in
  cones.
\newblock {\em Rev. Mat. Iberoam.}, 36(3):841--867, 2020.

\bibitem{Pr}
Jyotshana Prajapat.
\newblock Serrin's result for domains with a corner or cusp.
\newblock {\em Duke Math. J.}, 91(1):29--31, 1998.

\bibitem{Ra}
A.~G. Ramm.
\newblock Symmetry problem.
\newblock {\em Proc. Amer. Math. Soc.}, 141(2):515--521, 2013.

\bibitem{Re1}
W.~Reichel.
\newblock Radial symmetry for an electrostatic, a capillarity and some fully
  nonlinear overdetermined problems on exterior domains.
\newblock {\em Z. Anal. Anwendungen}, 15(3):619--635, 1996.

\bibitem{RRS}
Antonio Ros, David Ruiz, and Pieralberto Sicbaldi.
\newblock A rigidity result for overdetermined elliptic problems in the plane.
\newblock {\em Comm. Pure Appl. Math.}, 70(7):1223--1252, 2017.

\bibitem{RRS2}
Antonio Ros, David Ruiz, and Pieralberto Sicbaldi.
\newblock Solutions to overdetermined elliptic problems in nontrivial exterior
  domains.
\newblock {\em J. Eur. Math. Soc. (JEMS)}, 22(1):253--281, 2020.

\bibitem{RSW}
David Ruiz, Pieralberto Sicbaldi, and Jing Wu.
\newblock Overdetermined elliptic problems in onduloid-type domains with
  general nonlinearities.
\newblock {\em J. Funct. Anal.}, 283(12):Paper No. 109705, 26, 2022.

\bibitem{RSW2}
David Ruiz, Pieralberto Sicbaldi, and Jing Wu.
\newblock Modica-type estimates and curvature results for overdetermined
  elliptic problems.
\newblock {\em Commun. Contemp. Math.}, 27(5):Paper No. 2450050, 15, 2025.

\bibitem{Se}
James Serrin.
\newblock A symmetry problem in potential theory.
\newblock {\em Arch. Rational Mech. Anal.}, 43:304--318, 1971.

\bibitem{SS}
Luis Silvestre and Boyan Sirakov.
\newblock Boundary regularity for viscosity solutions of fully nonlinear
  elliptic equations.
\newblock {\em Comm. Partial Differential Equations}, 39(9):1694--1717, 2014.

\bibitem{SS2}
Luis Silvestre and Boyan Sirakov.
\newblock Overdetermined problems for fully nonlinear elliptic equations.
\newblock {\em Calc. Var. Partial Differential Equations}, 54(1):989--1007,
  2015.

\bibitem{Si}
Boyan Sirakov.
\newblock Symmetry for exterior elliptic problems and two conjectures in
  potential theory.
\newblock {\em Ann. Inst. H. Poincar\'e Anal. Non Lin\'eaire}, 18(2):135--156,
  2001.

\bibitem{Sto}
David Stolnicki.
\newblock A symmetry result for fully nonlinear problems in exterior domains.
\newblock {\em NoDEA Nonlinear Differential Equations Appl.}, 31(3):Paper No.
  42, 14, 2024.

\bibitem{WW}
Kelei Wang and Juncheng Wei.
\newblock On {S}errin's overdetermined problem and a conjecture of
  {B}erestycki, {C}affarelli and {N}irenberg.
\newblock {\em Comm. Partial Differential Equations}, 44(9):837--858, 2019.

\bibitem{We}
H.~F. Weinberger.
\newblock Remark on the preceding paper of {S}errin.
\newblock {\em Arch. Rational Mech. Anal.}, 43:319--320, 1971.

\end{thebibliography}
\end{document}